\documentclass[11pt]{amsart}

\usepackage[T1]{fontenc}
\usepackage{lmodern}
\usepackage{amsmath,amssymb,amsthm,mathtools}
\usepackage{geometry}
\usepackage{microtype}
\usepackage{enumitem}
\usepackage{aliascnt}
\usepackage[hidelinks]{hyperref}
\hypersetup{
  pdftitle={Branching and Grothendieck Limits for Towers of Cartan-Type Lie Algebras},
  pdfauthor={Chao Ma},
  pdfcreator={Chao Ma},
  pdfsubject={Induction, restriction and Grothendieck limits for the rank towers of the restricted simple Lie algebras of Cartan type, for every p-character},
  pdfkeywords={induction, restriction, branching rule, Grothendieck group, direct limit, inverse limit, Cartan matrix, restricted enveloping algebra, reduced enveloping algebra, p-character, restricted Lie algebra, Cartan type, Witt-Jacobson algebra, Special Lie algebra, Hamiltonian Lie algebra, contact Lie algebra, de Rham complex, Cartier operator, baby Verma module, exact category, Karoubi completion, Steinberg tensor product, symplectic group}
}

\setlist{nosep}

\newtheorem{theorem}{Theorem}[section]
\newaliascnt{proposition}{theorem}
\newtheorem{proposition}[proposition]{Proposition}
\aliascntresetthe{proposition}
\newaliascnt{lemma}{theorem}
\newtheorem{lemma}[lemma]{Lemma}
\aliascntresetthe{lemma}
\newaliascnt{corollary}{theorem}

\aliascntresetthe{corollary}
\newaliascnt{remark}{theorem}
\newtheorem{remark}[remark]{Remark}
\aliascntresetthe{remark}
\theoremstyle{definition}
\newaliascnt{definition}{theorem}
\newtheorem{definition}[definition]{Definition}
\aliascntresetthe{definition}

\newcommand{\Ind}{\operatorname{Ind}}
\newcommand{\Res}{\operatorname{Res}}

\newcommand{\Hom}{\operatorname{Hom}}
\newcommand{\End}{\operatorname{End}}
\newcommand{\Jac}{\operatorname{Jac}}
\newcommand{\cK}{\mathcal K}
\newcommand{\cP}{\mathcal P}
\newcommand{\cC}{\mathcal C}
\newcommand{\Witt}{\mathrm W}
\newcommand{\Spec}{\mathrm S}
\newcommand{\Ham}{\mathrm H}
\newcommand{\Cont}{\mathrm K}

\title{Branching and Grothendieck Limits for Towers of Cartan-Type Lie Algebras}
\author{Chao Ma}
\address{Independent Researcher, London, UK}
\email{raymond.ma@me.com}

\begin{document}
\begin{abstract}
Let $k$ be an algebraically closed field of characteristic $p>3$. Each of
the four families of restricted simple Lie algebras of Cartan type forms a
tower under the natural rank embeddings, and Benkart and Feldvoss asked how
induction, restriction and the Grothendieck group behave along these towers.
In this paper we compute the restriction of baby Verma modules along the
Hamiltonian and Contact towers. In the Hamiltonian case the restriction of
$Z_{m+1}(U)$ is $p^2$ times the symplectic branching of the source $U$. In
the Contact case the two new degree $-1$ fields no longer commute with the
smaller algebra, but the restriction has a filtration by baby Verma modules
whose Euler weights are shifted by the number of new letters, so that every
residue in $\mathbf F_p$ occurs $p$ times. The symplectic multiplicities
entering both formulas are given by Weyl characters and the Steinberg tensor
product theorem. For the Witt--Jacobson and Special towers we give the
exceptional restriction rows at zero character in closed form by means of
the truncated de Rham complex. We also show that the inverse limits of
Grothendieck groups under restriction are the integral duals of the direct
limits under induction and that the Cartan maps pass to the limit. Although
every finite-dimensional module over the direct-limit Lie algebra is
trivial, the induction limit is the Grothendieck group of an
idempotent-complete exact category built from the finite levels. These
limit statements hold for every compatible family of $p$-characters, while
already for $W(1;\mathbf1)$ the branching matrices depend on the height of
the character.
\end{abstract}
\maketitle

\section{Introduction}

\subsection{}
Let $k$ be an algebraically closed field of characteristic $p>3$. For a
restricted Lie algebra $\mathfrak g$ over $k$ we write $u_0(\mathfrak g)$ for
its restricted enveloping algebra and, for $\chi\in\mathfrak g^*$,
$u_\chi(\mathfrak g)$ for the reduced enveloping algebra. Each of the four
families of restricted simple Lie algebras of Cartan type forms a tower under
the natural rank embeddings. For instance, a derivation of the truncated
polynomial ring in $n$ variables extends trivially to $n+1$ variables and the
Special, Hamiltonian and Contact algebras behave in the same way
(Proposition~\ref{prop:towers}). In their survey of open problems on the
representation theory of simple modular Lie algebras, Benkart and Feldvoss
asked how induction, restriction and the Grothendieck group behave along these
towers \cite[Problem~2]{BenkartFeldvoss}.

To make the question precise one has to say which $p$-characters are allowed
and how the levels of a tower are compared. We call a family of
$p$-characters compatible if it is the restriction of a linear form on the
direct-limit Lie algebra $\mathfrak g_\infty=\bigcup_n\mathfrak g_n$. Induction
and restriction are kept as separate operations, so that they give a direct
and an inverse limit of Grothendieck groups.

\subsection{}
In this paper we compute the restriction of baby Verma modules along the
Hamiltonian and Contact towers and the exceptional restriction rows along the
Witt--Jacobson and Special towers. For a restricted module $U$ of the
degree-zero part, inflated to the nonnegative part, let $Z_n(U)$ be the
induced baby Verma module. In the Hamiltonian tower the two new degree $-1$
fields commute with the smaller algebra and we show that
\[
 [\Res Z_{m+1}(U)]=p^2\sum_\mu b^H_{U,\mu}[Z_m(L_m(\mu))],
\]
where $L_m(\mu)$ runs over the simple restricted $\mathfrak{sp}(2m)$-modules
and $b^H_{U,\mu}$ is the multiplicity of $L_m(\mu)$ in the restriction of $U$
(Theorem~\ref{thm:ham-standard}). In the Contact tower the two new degree $-1$
fields $\xi,\eta$ satisfy $[\xi,\eta]=\tau$, where $\tau$ is the old degree
$-2$ element. They commute with $\mathfrak{sp}(2m)$ and with the old negative
part, but the Euler element and the old positive part act on them
nontrivially. The PBW
filtration by the number of new letters nevertheless splits the restriction
into baby Verma modules and gives
\[
 [\Res Z_{m+1}(U)]
 =\sum_{0\le a,b<p}[Z_m(U'\otimes k_{-(a+b)})]
 =p\sum_{s\in\mathbf F_p}[Z_m(U'\otimes k_s)],
\]
where $U'$ is the restriction of $U$ to the old degree-zero part and $k_s$
has Euler weight $s$ and trivial symplectic action
(Theorem~\ref{thm:contact-standard}). The symplectic multiplicities entering
both formulas are computed from Weyl characters and the Steinberg tensor
product theorem (Proposition~\ref{prop:steinberg-bridge}).
Section~\ref{subsec:contact-example} determines all simple factors in the
restriction of the baby Verma modules of $K(5;\mathbf1)^{(1)}$ with
one-dimensional source to $K(3;\mathbf1)^{(1)}$ at $p=5,7$.

For the Witt--Jacobson and Special towers the exceptional simple modules at
zero character are de Rham boundaries \cite{Shen,Nakano} and their
restriction rows have closed forms. For the boundaries $B^r_n$ of the
Witt--Jacobson tower we prove (Proposition~\ref{prop:witt})
\[
 [\Res B_{n+1}^r]=p[B_n^r]+p[B_n^{r-1}]+(p-1)\tbinom n{r-1}[k].
\]
The reason is that the truncated de Rham complex in $n+1$ variables is the
tensor product of the complex in $n$ variables with the one-variable complex
$k[y]/(y^p)\to k[y]/(y^p)\,dy$, which splits into its cohomology
$k\oplus k[-1]$ and $p-1$ contractible pieces. The Special rows follow in
the same way from the divergence-free part (Proposition~\ref{prop:special}).
Section~\ref{subsec:small-rank} works out the rows for
$W(1;\mathbf1)\subset W(2;\mathbf1)$ and $S(3;\mathbf1)^{(1)}\subset
S(4;\mathbf1)^{(1)}$ at $p=5$.

\subsection{}
For reductive groups the analogous questions are governed by highest
weights. In characteristic zero the restriction of a simple
$\mathrm{Sp}_{2n}$-module to $\mathrm{Sp}_{2n-2}$ is given by the classical
branching rule, and in positive characteristic Baranov and Suprunenko
determined the composition factors and socle series of the restrictions of
the modular fundamental modules \cite[Theorem~1.1]{BaranovSuprunenko}. For the
Lie algebras of Cartan type much less is known. The simple modules of
$u_0(\mathfrak g_n)$ are heads of modules induced from the nonnegative part.
Shen realised these induced modules by means of his mixed products
\cite{Shen}, Nakano described the projective modules \cite{Nakano} and Holmes
computed the dimensions of the exceptional simple modules of the Contact
algebras \cite{HolmesContact}. For $W(1;\mathbf1)$ the simple modules at every
$p$-character are known from Chang's work \cite{Chang}, as presented by
Feldvoss and Nakano \cite{FeldvossNakano} and by Boe, Nakano and Wiesner
\cite{BoeNakanoWiesner}.

The tower question differs from the reductive one in two ways. The
restriction of a simple module to the smaller algebra need not be
semisimple, so multiplicities have to be read from projective covers rather
than from highest weights. Moreover every finite-dimensional
$\mathfrak g_\infty$-module is trivial (Proposition~\ref{prop:fd-union}), so
the stable object cannot be the module category of $\mathfrak g_\infty$
itself.

For a single step $\mathfrak g_n\subset\mathfrak g_{n+1}$, restricted PBW
makes $u_0(\mathfrak g_{n+1})$ free as a left and as a right
$u_0(\mathfrak g_n)$-module, so induction and restriction are exact. The
relative trace
$x\mapsto\operatorname{tr}_{\mathfrak g_{n+1}/\mathfrak g_n}(\operatorname{ad} x)$
is a Lie character of the perfect algebra $\mathfrak g_n$ and therefore
vanishes. Hence induction is also coinduction and is both left and right
adjoint to restriction (Proposition~\ref{prop:twist}). A multiplicity is the
dimension of a space of homomorphisms out of a projective cover, which we
write as the nullity of a linear system
(Proposition~\ref{prop:finite-branching}). We use it for the classical Levi rows, for the initial Special
step and in Theorem~\ref{thm:all-characters}(ii).

\subsection{}
Passing to the limit, simple and projective classes under induction and
restriction give four limit lattices. Theorem~\ref{thm:duality} identifies
each inverse limit with the integral dual of a direct limit and
Section~\ref{sec:cartan-limit} shows that the Cartan maps pass to the limit.
Since $\mathfrak g_\infty$ has no nontrivial finite-dimensional modules, we
realise the direct limit under induction by a category built from the finite
levels. It is the Grothendieck group of an idempotent-complete exact
category obtained as a filtered colimit of the finite module categories
(Theorem~\ref{thm:category}). All of this holds for every compatible family
of $p$-characters (Theorem~\ref{thm:all-characters}). The branching matrices
themselves, however, depend on the character and not only on the family, the
rank and $p$. Already for $W(1;\mathbf1)$ the number of simple modules depends
on the height of the character (Proposition~\ref{prop:no-uniform-row}).
On the level-graded lattice $\bigoplus_nK_0(u_0(\mathfrak g_n)\text{-mod})$
induction and restriction act as raising and lowering operators. For the
zero-character Witt--Jacobson tower the first level already has rank $p$, so
this lattice is not the Fock module of a single Heisenberg pair
(Remark~\ref{rem:rank-one-fock}).

The branching calculations of this paper complement the restricted extension
results of \cite{MaBF4a}, the nonzero-character extensions of \cite{MaBF4b}
and the Contact coefficient cohomology of \cite{MaBF4c}. Sections~2--4 treat
a single step, Sections~5--8 the limits and Sections~9 and~10 the
Hamiltonian and Contact towers.

\section{The four restricted towers}

Let $O(n;\mathbf1)$ be the truncated divided-power algebra.  We use the
restricted simple algebras of Cartan type, in the notation of
\cite{Strade},
\[
 \Witt(n;\mathbf1),\qquad
 \mathfrak s_n:=
 \begin{cases}
  \Spec(2;\mathbf1)^{(2)},&n=2,\\
  \Spec(n;\mathbf1)^{(1)},&n\ge3,
 \end{cases}
 \qquad
 \Ham(2m;\mathbf1)^{(2)},\qquad
 \Cont(2m+1;\mathbf1)^{(1)}.
\]

For a function $f$ we write $D_H(f)$ and $D_K(f)$ for the Hamiltonian and
contact derivations attached to $f$, as in \cite[\S4.2]{Strade}. In the
contact case $t$ denotes the contact variable.

In two variables a derivation is divergence free exactly when it is
Hamiltonian, so $\Spec(2;\mathbf1)=\Ham(2;\mathbf1)$ and the two towers
above begin at the same algebra
$\mathfrak s_2=\Spec(2;\mathbf1)^{(2)}=\Ham(2;\mathbf1)^{(2)}$.  They
separate immediately: the Special tower continues with
$\Spec(3;\mathbf1)^{(1)}$ and the Hamiltonian tower with
$\Ham(4;\mathbf1)^{(2)}$.

Throughout, $(\mathfrak g_n)$ denotes one of these four towers and
$A_n=u_0(\mathfrak g_n)$. In Section~\ref{sec:chars} the algebra $A_n$ is replaced by a
reduced enveloping algebra $u_{\chi_n}(\mathfrak g_n)$.

\begin{proposition}\label{prop:towers}
The natural rank maps give restricted embeddings
\begin{align*}
 \Witt(n;\mathbf1)&\hookrightarrow\Witt(n+1;\mathbf1),\\
 \mathfrak s_n&\hookrightarrow \mathfrak s_{n+1}\qquad(n\ge2),\\
 \Ham(2m;\mathbf1)^{(2)}&\hookrightarrow
       \Ham(2m+2;\mathbf1)^{(2)},\\
 \Cont(2m+1;\mathbf1)^{(1)}&\hookrightarrow
       \Cont(2m+3;\mathbf1)^{(1)}.
\end{align*}
\end{proposition}

\begin{proof}
For the Witt--Jacobson algebra we extend a derivation trivially in the new
variable.  For Special,
the generators
\[
 D_{ij}(f)=\partial_j(f)\partial_i-\partial_i(f)\partial_j
 \quad(1\le i,j\le n)
\]
are the identically named generators at rank $n+1$.  For $n\ge3$ this is
the usual embedding of $\Spec(n;\mathbf1)^{(1)}$ into
$\Spec(n+1;\mathbf1)^{(1)}$.  At the initial step, the same formula sends
the span of the $D_{ij}(f)$ with $i,j\le2$ into the span of the $D_{ij}(g)$
with $i,j\le3$, that is $\Spec(2;\mathbf1)^{(1)}$ into
$\Spec(3;\mathbf1)^{(1)}$. Since
$\Spec(2;\mathbf1)^{(2)}\subseteq\Spec(2;\mathbf1)^{(1)}$, it restricts to
$\Spec(2;\mathbf1)^{(2)}\hookrightarrow\Spec(3;\mathbf1)^{(1)}$.

For Hamiltonian type we add a symplectic pair $(x_{m+1},y_{m+1})$ and send
$D_H^{(m)}(f)$ to $D_H^{(m+1)}(f)$, with $f$ independent of the new pair.
The two new partial derivatives vanish, so the Poisson bracket of two old
functions is unchanged.  The second derived algebra
$\Ham(2m+2;\mathbf1)^{(2)}$ consists of the $D_H(f)$ for which $f$ has zero
coefficient at the top monomial of $O(2m+2;\mathbf1)$. An old function has
exponent zero in the new pair, so the map lands in the second derived algebra.

For Contact type we add the same pair and send $D_K^{(m)}(f)$ to
$D_K^{(m+1)}(f)$.  The new symplectic summand in the contact bracket
vanishes on old functions, while the Euler and contact-variable terms are
unchanged.  The derived algebra $\Cont(2m+3;\mathbf1)^{(1)}$ contains every
$D_K(f)$ for which $f$ has zero coefficient at the top monomial, and again an
old function has exponent zero in the new pair, so the map lands in the
derived Contact algebra.  For $W,S,H$ these maps extend derivations trivially in the new
variables and hence commute with $p$th powers. For Contact the image of
$D_K(f)$ is $D_K(f)+f_tE_{\rm new}$ in the ambient derivation algebra,
where $E_{\rm new}$ is the Euler operator on the new plane. The contact
form satisfies $L_{D_K(f)}\omega=2f_t\omega$. Let $f^{[p]}$ be the function
with $D_K(f)^{[p]}=D_K(f^{[p]})$. Applying $p$th powers gives
\[
 (f^{[p]})_t=D_K(f)^{p-1}(f_t)+f_t^p.
\]
On each new-plane monomial, $E_{\rm new}$ has an eigenvalue in
$\mathbf F_p$. The identity
$(D+h)^p=D^p+D^{p-1}(h)+h^p$ for a derivation $D$ and a multiplication
operator $h$ therefore shows that this map commutes with restricted
powers too, so all four embeddings are restricted.
\end{proof}

\begin{proposition}\label{prop:twist}
For each adjacent inclusion $\mathfrak g_n\subseteq\mathfrak g_{n+1}$,
\[
 \delta_n(x)=\operatorname{tr}_{\mathfrak g_{n+1}/\mathfrak g_n}
 (\operatorname{ad}x)
\]
is zero.  Consequently
\[
 \Ind_{A_n}^{A_{n+1}}\cong\operatorname{Coind}_{A_n}^{A_{n+1}},
\]
and induction is both left and right adjoint to restriction.
\end{proposition}

\begin{proof}
The trace of a commutator is zero, so $\delta_n$ is a Lie character of
$\mathfrak g_n$.  Each algebra in the displayed towers is perfect, whence
$\delta_n=0$.  By the Frobenius-extension formula for restricted and reduced
enveloping algebras \cite{BellFarnsteiner}, coinduction is induction twisted
by $\delta_n$, which is now trivial.
\end{proof}

\section{Finite branching}\label{sec:finite}

\begin{lemma}\label{lem:packet}
Let $A$ be a finite-dimensional algebra over $k$, given by a basis and its
multiplication table.  Then a label set $\Lambda_A$ and, for every
$\alpha\in\Lambda_A$, a simple module $S_\alpha$, a primitive idempotent
$e_\alpha$ and its projective cover $P_\alpha=Ae_\alpha$ are determined by
the structure constants, as the solutions of a finite system
of polynomial equations in those constants.
\end{lemma}

\begin{proof}
For each possible dimension, ideals are points of a Grassmannian cut out by
the left- and right-stability equations.  Nilpotence is the finite
condition $I^{\dim A}=0$.  The unique nilpotent ideal of maximal dimension
is $\Jac(A)$. The quotient $A/\Jac(A)$ is split semisimple.  Solving the
central-idempotent equations separates its matrix factors, whose primitive
idempotents lift through the nilpotent ideal.  A column of
each matrix factor gives the corresponding simple module and $Ae_\alpha$
is its projective cover.  All equations use only the original structure
constants.  An ordering of the lifted primitive representatives fixes the
labels.
\end{proof}

\begin{lemma}\label{lem:hom-mult}
Let $B$ be a finite-dimensional algebra over $k$, let $S_1,\ldots,S_t$ be
its simple modules and let $P_i\twoheadrightarrow S_i$ be their projective
covers.  For every finite-dimensional $B$-module $M$,
\[
 [M:S_i]=\dim_k\Hom_B(P_i,M).
\]
\end{lemma}

\begin{proof}
The functor $\Hom_B(P_i,-)$ is exact.  Since $k$ is algebraically closed,
\[
 \dim_k\Hom_B(P_i,S_j)=\delta_{ij}.
\]
Applying this exact functor to a composition series of $M$ proves the
lemma.
\end{proof}

We choose algebra generators $x_1,\ldots,x_s$ of $B$.  If $P$ and $M$ have
action matrices $\rho_P(x_a)$ and $\rho_M(x_a)$, an unknown matrix $F:P\to
M$ is $B$-linear precisely when
\begin{equation}\label{eq:intertwiner}
 F\rho_P(x_a)-\rho_M(x_a)F=0
 \qquad(1\le a\le s).
\end{equation}
Write $\Gamma_{B;P,M}$ for the coefficient matrix obtained by stacking
these linear equations.

\begin{proposition}\label{prop:finite-branching}
Let $B\hookrightarrow A$ be an inclusion of finite-dimensional algebras
given by structure constants, with simple modules and projective covers as
in Lemma~\ref{lem:packet}.  Then the restriction and induction matrices are
given by
\begin{align}
 r_{\alpha\beta}
 &=[\Res_B^A S_\alpha:S_\beta]
 =\operatorname{nullity}\Gamma_{B;P_\beta,S_\alpha},
 \label{eq:R}\tag{R}\\
 i_{\beta\alpha}
 &=[A\otimes_BS_\beta:S_\alpha]
 =\operatorname{nullity}\Gamma_{A;P_\alpha,A\otimes_BS_\beta}.
 \label{eq:I}\tag{I}
\end{align}
\end{proposition}

\begin{proof}
The inclusion restricts the action matrices of $S_\alpha$ to $B$.
Equation~\eqref{eq:intertwiner} and Lemma~\ref{lem:hom-mult} give
\eqref{eq:R}.  A basis of the finite-dimensional space $A$, together with
its structure constants, determines the action matrices of
$A\otimes_BS_\beta$.  Applying the same lemma over $A$ gives
\eqref{eq:I}.  By Lemma~\ref{lem:packet} the labels $\alpha$ and $\beta$ run
over all simple modules of $A$ and of $B$.
\end{proof}

For the four towers let
\[
 K_n=K_0(A_n\text{-mod}),\qquad Q_n=K_0(A_n\text{-proj})
\]
be the free lattices on simple and on projective classes. We write
classes as column vectors.  Let $R_n:K_{n+1}\to K_n$ and $I_n:K_n\to K_{n+1}$ be the
matrices of Proposition~\ref{prop:finite-branching}.  Let $C_n$ be the Cartan matrix whose
$\lambda$-th column is the simple-basis class of $P_n(\lambda)$.

\begin{proposition}[Cartan compatibility]\label{prop:cartan}
Induction on projective classes has matrix $R_n^{\mathsf T}$, restriction
on projective classes has matrix $I_n^{\mathsf T}$ and
\begin{equation}\label{eq:cartan}
 I_nC_n=C_{n+1}R_n^{\mathsf T}.
\end{equation}
\end{proposition}

\begin{proof}
Since $A_{n+1}$ is free on both sides over $A_n$, restriction is exact and
induction preserves projectives, while induction is exact and, being also
right adjoint to restriction by Proposition~\ref{prop:twist}, restriction
preserves projectives as well.  Both maps are defined on
projective classes.  Adjunction gives
\[
 \dim\Hom_{A_{n+1}}(\Ind P_n(\lambda),S_{n+1}(\mu))
 =[\Res S_{n+1}(\mu):S_n(\lambda)].
\]
This proves the first assertion.  Biadjunction proves the second.  Applying
the class map from projectives to modules to the first assertion gives
\eqref{eq:cartan}.
\end{proof}

\begin{definition}\label{def:exceptional}
Let $\mathfrak g_n$ be one of the four algebras, with its standard grading
and let $\mathfrak g_{n,\ge0}$ be the nonnegative part.  For a simple
restricted $\mathfrak g_{n,0}$-module $U$, inflated to
$\mathfrak g_{n,\ge0}$ by the zero action of the positive part, write
\[
 Z_n(U)=u_0(\mathfrak g_n)\otimes_{u_0(\mathfrak g_{n,\ge0})}U
\]
for the associated parabolically induced module.  The label of $U$ is
\emph{nonexceptional} if $Z_n(U)$ is simple and \emph{exceptional}
otherwise.  A simple $u_0(\mathfrak g_n)$-module is called exceptional if
it is the head of an exceptional $Z_n(U)$.
\end{definition}

For the Witt--Jacobson and Special towers the exceptional simple modules are
the de Rham modules of the next section, by the classification of Shen and
Nakano \cite{Shen,Nakano}.

\section{Closed Witt--Jacobson and Special rows}\label{sec:closed}

In the Witt--Jacobson and Special towers the exceptional rows can be
computed from the truncated de Rham complex.

Let $O_{n+1}=O_n\otimes O_y$, so that
$\Omega_{n+1}^\bullet=\Omega_n^\bullet\otimes\Omega_y^\bullet$ as complexes
of modules for the old algebra, which acts trivially on the second factor.
The one-variable complex $O_y\to O_ydy$ has kernel $k$ and cokernel
$ky^{p-1}dy$ and the pairs $(y^i,iy^{i-1}dy)$ with $1\le i\le p-1$ split
off as contractible summands.  Thus
\[
 \Omega_y^\bullet\cong k\oplus k[-1]\oplus(p-1)\,C,
 \qquad C=(k\xrightarrow{\ \mathrm{id}\ }k),
\]
as complexes of vector spaces. Write
$B_n^r=\operatorname{im}(d:\Omega_n^{r-1}\to\Omega_n^r)$.  Tensoring the
three summands with $\Omega_n^\bullet$ contributes $B_n^r$, $B_n^{r-1}$ and
$B^r(\Omega_n^\bullet\otimes C)$ to degree $r$ boundaries.  For the last,
write $C=ku\oplus kv$ with $du=v$. The degree $r-1$ part of
$\Omega_n^\bullet\otimes C$ is $\Omega_n^{r-1}u\oplus\Omega_n^{r-2}v$ and
\[
 d(\omega u)=(d\omega)u+(-1)^{r-1}\omega v,
 \qquad
 d(\theta v)=(d\theta)v,
\]
so that $\omega\mapsto(d\omega)u+(-1)^{r-1}\omega v$ is an injective map
of modules from $\Omega_n^{r-1}$ whose image already contains
$(d\theta)v$ for every $\theta$.  Hence
$B^r(\Omega_n^\bullet\otimes C)\cong\Omega_n^{r-1}$ and we obtain the
module isomorphism
\begin{equation}\label{eq:boundary}
 \Res B_{n+1}^r
 \cong B_n^r\oplus B_n^{r-1}\oplus(p-1)\Omega_n^{r-1}.
\end{equation}

\begin{proposition}[Witt--Jacobson exceptional rows]\label{prop:witt}
For the Witt--Jacobson tower,
\[
 [\Res B_{n+1}^r]
 =p[B_n^r]+p[B_n^{r-1}]
 +(p-1)\binom n{r-1}[k],
\]
where $B_n^r=0$ if $r<1$ or $r>n$.
\end{proposition}

\begin{proof}
Cartan's homotopy formula $L_D=d\iota_D+\iota_Dd$ shows that the
Witt--Jacobson algebra acts trivially on the truncated de Rham cohomology.
That cohomology is the exterior algebra on the classes
$[x_i^{p-1}dx_i]$, so it has dimension $\binom nq$ in degree $q$
\cite[\S4.2]{Strade}.  Hence
\[
 [\Omega_n^q]=[B_n^q]+\binom nq[k]+[B_n^{q+1}].
\]
Substituting this identity into \eqref{eq:boundary} gives the formula.
\end{proof}

The two adjacent exceptional coefficients are constant, but the trivial
coefficient $(p-1)\binom n{r-1}$ grows with $n$, so the branching graph
changes along the tower.

For the Special tower and $n\ge3$ we use the labels
\[
 E_0(n)=k,\qquad E_1(n)=O_n^\circ/k,\qquad
 E_r(n)=B_n^r\quad(2\le r\le n-1),
\]
where $O_n^\circ$ is the kernel of the top-coefficient functional.

\begin{proposition}[Special exceptional rows]\label{prop:special}
For $n\ge3$, the exceptional restriction rows are
\begin{align*}
 [\Res E_0(n+1)]&=[E_0(n)],\\
 [\Res E_1(n+1)]&=p[E_1(n)]+2(p-1)[E_0(n)],\\
 [\Res E_2(n+1)]&=p[E_2(n)]+p[E_1(n)]\\
 &\quad+\bigl(1+(p-1)(n+1)\bigr)[E_0(n)],\\
 [\Res E_r(n+1)]&=p[E_r(n)]+p[E_{r-1}(n)]
 +(p-1)\binom n{r-1}[E_0(n)]
 \quad(3\le r\le n-1),\\
 [\Res E_n(n+1)]&=p[E_1(n)]+p[E_{n-1}(n)]
 +\bigl(1+(p-1)(n+1)\bigr)[E_0(n)].
\end{align*}
\end{proposition}

\begin{proof}
As modules for the smaller Special algebra,
\[
 O_{n+1}^\circ\cong(p-1)O_n\oplus O_n^\circ.
\]
Together with $[O_n]=2[E_0]+[E_1]$ and
$[O_n^\circ]=[E_0]+[E_1]$, this gives the $E_1$ row.  Further,
\[
 [B_n^1]=[E_1]+[E_0],\qquad
 B_n^n\cong O_n^\circ\,\mathrm{vol},\qquad
 [B_n^n]=[E_1]+[E_0]
\]
by the invariant volume form.  The remaining de Rham rows are
\begin{align*}
 [\Omega_n^1]&=(n+1)[E_0]+[E_1]+[E_2],\\
 [\Omega_n^q]&=\binom nq[E_0]+[E_q]+[E_{q+1}]
 \quad(2\le q\le n-2),\\
 [\Omega_n^{n-1}]&=(n+1)[E_0]+[E_1]+[E_{n-1}].
\end{align*}
Substitution in \eqref{eq:boundary} proves all displayed rows.
\end{proof}

The initial Special step
$\Spec(2;\mathbf1)^{(2)}\hookrightarrow\Spec(3;\mathbf1)^{(1)}$
has no de Rham labels of this kind. Its restriction and induction matrices
are given by Proposition~\ref{prop:finite-branching}.

For a nonexceptional Witt--Jacobson or Special parabolically induced module, Shen's mixed-product realization \cite{Shen} gives
\[
 \Res Z_{n+1}(U)
 \cong O_y\otimes Z_n(\Res U).
\]
Its restriction, in the basis of parabolically induced modules, is $p$ times the restricted classical-Levi row, which
Proposition~\ref{prop:finite-branching} computes from the multiplication table.
At an exceptional label in the sense of
Definition~\ref{def:exceptional}, Proposition~\ref{prop:witt} or
\ref{prop:special} supplies the class in the simple basis.

\subsection{Small-rank restriction rows}\label{subsec:small-rank}
For $p=5$, the boundary $B_1^1$ is the four-dimensional simple module
$S$ of $W(1;\mathbf1)$: differentiation identifies it with $O_1/k$.
The two nontrivial exceptional simples of $W(2;\mathbf1)$ are
$B_2^1,B_2^2$. Proposition~\ref{prop:witt} gives
\[
 [\Res B_2^1]=[\Res B_2^2]=5[S]+4[k],
 \qquad 5\cdot4+4=24.
\]
For $\Spec(3;\mathbf1)^{(1)}\subset\Spec(4;\mathbf1)^{(1)}$, the simple labels
$E_0,E_1,E_2$ defined above have dimensions $1,123,248$.
The boundary splitting gives
\[
 [B_3^1]=[B_3^3]=[E_1]+[E_0],\quad [B_3^2]=[E_2],\quad
 [\Omega_3^1]=[\Omega_3^2]=4[E_0]+[E_1]+[E_2].
\]
Thus both $E_2(4)=B_4^2$ and $E_3(4)=B_4^3$ restrict with class
$17[E_0]+5[E_1]+5[E_2]$. The identity
$\Res O_4^\circ\cong4O_3\oplus O_3^\circ$, followed by the quotient by
constants, gives $[\Res E_1(4)]=8[E_0]+5[E_1]$.
The resulting submatrix, with old simple labels as rows and new labels
as columns, is
\[
 \begin{array}{c|rrrr}
 &E_0(4)&E_1(4)&E_2(4)&E_3(4)\\\hline
 E_0(3)&1&8&17&17\\
 E_1(3)&0&5&5&5\\
 E_2(3)&0&0&5&5
 \end{array}.
\]
The column dimensions are $1,623,1872,1872$, since
$8+5\cdot123=623$ and $17+5\cdot123+5\cdot248=1872$.

\section{Four stable lattices}\label{sec:lattices}

Throughout, $X\in\{\Witt,\Spec,\Ham,\Cont\}$ denotes the family of the
tower $(\mathfrak g_n)$ and is used as a subscript on the objects attached
to it.

With $K_n$ and $Q_n$ as in Section~\ref{sec:finite}, the bases of simple modules and projective covers have the perfect head
pairing
\[
 \langle[P_n(\lambda)],[S_n(\mu)]\rangle_n=\delta_{\lambda\mu}.
\]
Define
\begin{align*}
 \cP^{\mathrm{ind}}&=\varinjlim(Q_n,R_n^{\mathsf T}),&
 \cK^{\mathrm{res}}&=\varprojlim(K_n,R_n),\\
 \cK^{\mathrm{ind}}&=\varinjlim(K_n,I_n),&
 \cP^{\mathrm{res}}&=\varprojlim(Q_n,I_n^{\mathsf T}).
\end{align*}

\begin{theorem}\label{thm:duality}
There are canonical integral identifications
\[
 \cK^{\mathrm{res}}
 \cong\Hom_{\mathbb Z}(\cP^{\mathrm{ind}},\mathbb Z),
 \qquad
 \cP^{\mathrm{res}}
 \cong\Hom_{\mathbb Z}(\cK^{\mathrm{ind}},\mathbb Z).
\]
\end{theorem}

\begin{proof}
For $[\xi_n]\in\cP^{\mathrm{ind}}$ with $\xi_n\in Q_n$ and
$(x_m)\in\cK^{\mathrm{res}}$, put
\[
 \langle[\xi_n],(x_m)\rangle_\infty=\langle \xi_n,x_n\rangle_n.
\]
It is well-defined because
\[
 \langle R_n^{\mathsf T}\xi_n,x_{n+1}\rangle_{n+1}
 =\langle \xi_n,R_nx_{n+1}\rangle_n.
\]
Since every finite-level lattice is finite free,
$\Hom_{\mathbb Z}(-,\mathbb Z)$ sends its filtered direct limit to the
stated inverse limit.  The second identification is proved in the same
way, with $I_n$ in place of $R_n^{\mathsf T}$.
\end{proof}

The limits have concrete presentations.  If $j_n$ denotes inclusion in a
direct sum, then
\begin{equation}\label{eq:colim}
 \cK^{\mathrm{ind}}
 \cong\operatorname{coker}\left(
 \bigoplus_{n\ge1}K_n\xrightarrow{\partial_I}
 \bigoplus_{n\ge1}K_n\right),
 \qquad
 \partial_I(j_nx)=j_nx-j_{n+1}I_nx.
\end{equation}
Its positive cone is the image of $\bigoplus_nK_n^+$.  On the other hand,
\begin{equation}\label{eq:lim}
 \cK^{\mathrm{res}}
 =\{(x_n)\in\prod_{n\ge1}K_n:x_n=R_nx_{n+1}\},
\end{equation}
with the coordinatewise positive cone.  The two projective limits have the
same presentations with the transpose transition maps.

\section{The limit Cartan map and the commutator of induction and restriction}\label{sec:cartan-limit}

Let $c_n:Q_n\to K_n$ send a projective module to its composition-factor
class.  Proposition~\ref{prop:cartan} says that the squares
\[
\begin{array}{ccc}
Q_n&\xrightarrow{R_n^{\mathsf T}}&Q_{n+1}\\
\downarrow c_n&&\downarrow c_{n+1}\\
K_n&\xrightarrow{I_n}&K_{n+1}
\end{array}
\]
commute.

\begin{definition}
The induced map
\[
 c_\infty:\cP^{\mathrm{ind}}\longrightarrow\cK^{\mathrm{ind}}
\]
is the \emph{limit Cartan map} of the tower.
\end{definition}

On the graded lattice $\mathcal K_X^{\mathrm{gr}}=\bigoplus_{n\ge1}K_n$, define
\[
 \mathcal U|_{K_n}=I_n,\qquad \mathcal D|_{K_{n+1}}=R_n.
\]
These operators are homogeneous of degree $\pm1$ for the level grading, so
$\mathcal D\mathcal U$ and $\mathcal U\mathcal D$ preserve each summand $K_n$
and the rank-$n$ block of their commutator is
\begin{equation}\label{eq:theta}
 \Theta_n=[\mathcal D,\mathcal U]|_{K_n}
 =R_nI_n-I_{n-1}R_{n-1},
\end{equation}
where the second term is omitted at the first level.

Let $e_n$ be the level projector.  The subalgebra
\[
 \mathfrak B_X
 =\mathbb Z\langle e_n,\mathcal U,\mathcal D:n\ge1\rangle
 \subseteq\End_{\mathbb Z}(\mathcal K_X^{\mathrm{gr}})
\]
is locally unital and satisfies
\[
 e_ne_m=\delta_{nm}e_n,\qquad
 \mathcal Ue_n=e_{n+1}\mathcal U,\qquad \mathcal De_{n+1}=e_n\mathcal D,
\]
\[
 e_n(\mathcal D\mathcal U-\mathcal U\mathcal D)e_n=\Theta_ne_n.
\]

\section{The direct-limit Lie algebra and the stable exact category}

Put
\[
 \mathfrak g_\infty=\bigcup_{n\ge1}\mathfrak g_n.
\]

\begin{proposition}[Finite-dimensional representations of the union]
\label{prop:fd-union}
Every finite-dimensional $\mathfrak g_\infty$-module is trivial.  In particular
\[
 K_0(\mathfrak g_\infty\text{-mod}_{\rm fd})\cong\mathbb Z.
\]
\end{proposition}

\begin{proof}
Let $V$ be finite-dimensional.  Since $\dim\mathfrak g_n\to\infty$, for all
sufficiently large $n$ one has
$\dim\mathfrak g_n>\dim\mathfrak{gl}(V)$.  The kernel of the representation
$\mathfrak g_n\to\mathfrak{gl}(V)$ is an ideal.  As $\mathfrak g_n$ is
simple, the map is either injective or zero, but injectivity is impossible
by dimension, so $\mathfrak g_n$ acts trivially.  Every fixed $\mathfrak g_r$
lies in such a larger $\mathfrak g_n$, hence also acts trivially, and so
does $\mathfrak g_\infty$.
\end{proof}

In place of the finite-dimensional module category of $\mathfrak g_\infty$
we use a category assembled from the finite levels. For $r\ge n$ let
$\Ind_n^r$ be iterated induction. We define an additive
category $\cC_X^{\mathrm{ind}}$ whose objects are pairs $(n,M)$ with
$M\in A_n\text{-mod}$ and whose morphisms are
\begin{equation}\label{eq:hom-colim}
 \Hom_{\cC_X^{\mathrm{ind}}}((n,M),(m,N))
 =\varinjlim_{r\ge n,m}
 \Hom_{A_r}(\Ind_n^rM,\Ind_m^rN).
\end{equation}
A sequence is a conflation if it is isomorphic to the image of a short
exact sequence at some finite level.

\begin{lemma}\label{lem:exact}
The category $\cC_X^{\mathrm{ind}}$ is an idempotent-complete exact
category.
\end{lemma}

\begin{proof}
Exactness of induction permits all diagrams to be moved to a common finite
level. The exact-category axioms then follow from the corresponding axioms
in $A_r\text{-mod}$.

Let $\varepsilon$ be an idempotent of $(n,M)$.  It is represented at some
level $r$ by an endomorphism $\varepsilon_r$ of $\Ind_n^rM$.  The equality
$\varepsilon^2=\varepsilon$ in the filtered colimit holds at some later level
$s$, so the induced endomorphism $\varepsilon_s$ is an idempotent in the
abelian category $A_s\text{-mod}$ and
\[
 \Ind_n^sM\cong\operatorname{im}\varepsilon_s\oplus\ker\varepsilon_s.
\]
Both summands and the splitting maps occur in the colimit category, so
$\varepsilon$ splits.
\end{proof}

\begin{theorem}\label{thm:category}
There is a canonical ordered-group isomorphism
\[
 K_0(\cC_X^{\mathrm{ind}})
 \cong\varinjlim(K_n,I_n)=\cK_X^{\mathrm{ind}}.
\]
\end{theorem}

\begin{proof}
The identity of $\Ind_n^{n+1}M$ identifies $(n,M)$ with
$(n+1,\Ind_n^{n+1}M)$ in the colimit category.  Hence the finite-level maps
to $K_0(\cC_X^{\mathrm{ind}})$ induce a homomorphism from the direct limit.
It is surjective because every object occurs at a finite level.  Every
defining $K_0$ relation comes from a conflation and by definition that
conflation is represented by a short exact sequence at one finite level
after passage to a common rank, so the relation already holds in
the direct limit.  This proves injectivity.  Effective classes give the
asserted positive cone.  Lemma~\ref{lem:exact} shows that no subsequent
Karoubi completion enlarges the group.
\end{proof}

\section{Arbitrary \texorpdfstring{$p$}{p}-characters}\label{sec:chars}

By definition a compatible family of $p$-characters is
$\chi_n=\chi|_{\mathfrak g_n}$ for a linear form $\chi$ on $\mathfrak g_\infty$.

\begin{theorem}\label{thm:all-characters}
Let $k$ be algebraically closed of characteristic $p>3$ and let $\chi$ be
any linear form on $\mathfrak g_\infty$.  Set
$\chi_n=\chi|_{\mathfrak g_n}$ and
$A_n=u_{\chi_n}(\mathfrak g_n)$.  Then:
\begin{enumerate}[label=\textup{(\roman*)}]
\item there is a unital inclusion
$A_n\hookrightarrow A_{n+1}$ making $A_{n+1}$ free of finite rank as a left
and as a right $A_n$-module.
\item induction and restriction are exact and biadjoint and every
branching multiplicity is the nullity of
Proposition~\ref{prop:finite-branching}.
\item the four limit lattices, the limit Cartan map, the
algebra $\mathfrak B_X$ and the idempotent-complete filtered colimit of the
finite module categories exist for this tower, with
\[
 K_0(\cC_X^{\mathrm{ind}})
 \cong\varinjlim K_0(A_n\text{-mod}).
\]
\end{enumerate}
\end{theorem}

\begin{proof}
Since the embeddings of
Proposition~\ref{prop:towers} preserve restricted powers, compatibility
sends each reduced relation to the corresponding relation at the next
level. We extend a basis of $\mathfrak g_n$ to one of $\mathfrak g_{n+1}$.
The exponent-$<p$ PBW monomials in that order prove injectivity and give
a right $A_n$-basis of $A_{n+1}$. Reversing the order gives a left basis,
both of size $p^{\dim\mathfrak g_{n+1}-\dim\mathfrak g_n}$. This proves (i).

Restriction is exact and right freeness makes extension of scalars exact.
The tensor--Hom adjunction makes induction left adjoint to restriction.
The relative trace $\operatorname{tr}_{\mathfrak g_{n+1}/\mathfrak g_n}
(\operatorname{ad}x)$ vanishes because the smaller Lie algebra is perfect.
By \cite{BellFarnsteiner} the PBW coefficient functional makes
$A_{n+1}$ a Frobenius extension of $A_n$ for every character, with
Nakayama twist given by this relative trace. The argument of
Proposition~\ref{prop:twist} therefore identifies induction
with coinduction for these reduced algebras. This gives the other
adjunction. For a primitive projective $P_\beta$, the functor
$\Hom(P_\beta,-)$ is exact and takes value $\delta_{\beta\gamma}$ on a
simple $S_\gamma$. Applying it to a composition series of the restricted
or induced module gives the two nullities of
Proposition~\ref{prop:finite-branching}, proving (ii).

For (iii), the proofs of Proposition~\ref{prop:cartan},
Theorem~\ref{thm:duality}, formula \eqref{eq:theta},
Lemma~\ref{lem:exact} and Theorem~\ref{thm:category} use only that
$A_n\subseteq A_{n+1}$ is a unital inclusion of finite-dimensional algebras,
free on both sides, for which induction and restriction are exact and
biadjoint. By (i) and (ii) these hypotheses hold for the reduced algebras,
so the same arguments give (iii).
\end{proof}

\begin{remark}
Proposition~\ref{prop:fd-union} concerns ordinary Lie-algebra
homomorphisms $\mathfrak g_\infty\to\mathfrak{gl}(V)$. If $\chi_n(x)\neq0$,
then $x^p-x^{[p]}$ acts on a $u_{\chi_n}(\mathfrak g_n)$-module by
$\chi_n(x)^p\neq0$, so such a module does not come from a restricted
representation of $\mathfrak g_\infty$. For nonzero $\chi$ the Grothendieck
object is therefore the colimit of Theorem~\ref{thm:all-characters}(iii),
not $K_0(\mathfrak g_\infty\text{-mod}_{\rm fd})$.
\end{remark}

Let $h(\chi)$ denote the height of a $p$-character $\chi$ of a
restricted Cartan-type Lie algebra, as defined in
\cite[(2.4)]{BenkartFeldvoss}.\footnote{On $W(1;\mathbf1)$ this height coincides
with Chang's index $r(\chi)$, which we use in
Remark~\ref{rem:middle-height}.}

\begin{proposition}\label{prop:no-uniform-row}
There is no matrix, depending only on the family, the rank and $p$, which
equals the simple branching matrix of every nonzero compatible tower.
\end{proposition}

\begin{proof}
On $W(1;\mathbf1)$ a character of height $0$ has $p-1$ simple modules
\cite[Hauptsatz~$2'$]{Chang}, \cite[\S4.1]{BoeNakanoWiesner}, while a
character of height $r$ with $1<r<p-1$ has exactly one
\cite[Hauptsatz~1]{Chang}, \cite[\S4.3]{BoeNakanoWiesner}. The standard
basis elements $x^{(a)}\partial_i$ of $W(n;\mathbf1)$ contain those of $W(1;\mathbf1)$
and of every $W(r;\mathbf1)$ with $r<n$. Extend each of the two characters to
$W(n;\mathbf1)$ by zero on the standard basis elements outside $W(1;\mathbf1)$. These
extensions are compatible with the Witt--Jacobson embeddings and define
two compatible towers whose Grothendieck groups at the first rank have
different ranks.
\end{proof}

\begin{remark}\label{rem:middle-height}
Let $p\ge5$ and let $1<r(\chi)<p-1$ on $W(1;\mathbf1)$. By
\cite[\S4.3]{BoeNakanoWiesner}, citing \cite[Hauptsatz~1]{Chang}, the
unique simple $u_\chi(W(1;\mathbf1))$-module is
$u_\chi(W(1;\mathbf1))\otimes_{u_\chi(W_s)}k_\chi$ with $s=\lfloor r(\chi)/2\rfloor$
and $k_\chi$ one-dimensional. The subalgebra
$W_s=\operatorname{span}\{e_s,\ldots,e_{p-2}\}$ has codimension $s+1$
\cite[\S1.3]{BoeNakanoWiesner}, so restricted PBW shows that this module has
dimension $p^{\lfloor r(\chi)/2\rfloor+1}$.
\end{remark}

\begin{remark}\label{rem:rank-one-fock}
On the zero-character Witt--Jacobson tower the simple restricted
$W(1;\mathbf1)$-modules are $L(0),\ldots,L(p-1)$ \cite{Chang},
\cite[\S\S1,2]{FeldvossNakano}, \cite[\S3.1]{BoeNakanoWiesner}, so $K_1$ is
free of rank $p$. The level-graded lattice
$\mathcal K_X^{\mathrm{gr}}=\bigoplus_nK_n$, with levels as weights, is
not the irreducible Fock module of a single Heisenberg pair,
whose weight spaces have rank one.
\end{remark}

\section{Hamiltonian and Contact baby Verma modules}

Throughout this section we use the standard gradings
\cite[\S4.2, pp.~188--191]{Strade}: the degree-zero part of
$\Ham(2m;\mathbf1)^{(2)}$ is $\mathfrak{sp}(2m)$, the degree-zero part of
$\Cont(2m+1;\mathbf1)^{(1)}$ is $\mathfrak{sp}(2m)\oplus kz$ with $z=D_K(t)$ the
Euler element and in the contact case the grading starts in degree $-2$.

In the Witt--Jacobson and Special towers one new coordinate appears at each
step, which accounts for the factor $p$ in Section~\ref{sec:closed}. In the Hamiltonian and
Contact towers a symplectic pair is added, so $p^2$ monomials in the new
pair appear.  In this section a baby Verma module\footnote{In
Definition~\ref{def:exceptional} these modules are called parabolically
induced. For Lie algebras of Cartan type the name baby Verma module is also
common, by analogy with the classical case.} is a module $Z_n(U)$ as in
Definition~\ref{def:exceptional}, where $U$ is now any finite-dimensional
restricted module for the degree-zero subalgebra.

\begin{theorem}\label{thm:ham-standard}
Let $p>3$.  Write $H(2m)$ for the second derived Hamiltonian algebra in
$m$ symplectic pairs and $L_m(\mu)$, with $\mu$ $p$-restricted, for the
simple restricted $\mathfrak{sp}(2m)$-modules.  Let $U$ be a restricted
$\mathfrak{sp}(2m+2)$-module,
inflated to the nonnegative part of $H(2m+2)$ by the zero action of the
positive part and let $Z_{m+1}(U)$ be the baby Verma module.  Then, as
modules for $H(2m)$,
\[
 Z_{m+1}(U)
 \cong
 O(x_{m+1},y_{m+1})\otimes Z_m(\operatorname{Res} U),
\]
where the first factor is trivial of dimension $p^2$.  Consequently
\[
 [\Res Z_{m+1}(U)]
 =p^2\sum_\mu b^H_{U,\mu}[Z_m(L_m(\mu))],
\]
with $b^H_{U,\mu}=[\Res_{\mathfrak{sp}(2m)}U:L_m(\mu)]$ the Jordan--H\"older
multiplicity.  If the labels of $U$ and of the
$L_m(\mu)$ occurring are nonexceptional, then by
Definition~\ref{def:exceptional} the corresponding baby Verma modules are
simple, so the displayed identity is already the simple row.
\end{theorem}

\begin{proof}
The degree $-1$ space consists of Hamiltonian derivations of linear
functions.  The symplectic form is nondegenerate, so this space has
dimension $2m+2$.  Only the top monomial is excluded in the second derived
algebra, so the degree $-1$ space survives.  The Poisson bracket of
linear functions is constant and the Hamiltonian derivation of a constant
is zero, so the degree $-1$ space is abelian.  A constant-coefficient
derivation of degree $-1$ has vanishing $p$-map.

We split the symplectic space as the old $2m$-plane plus a new plane.  An old
Hamiltonian field $D_H(f)$ has $f$ in the old variables only and a new
degree $-1$ field is $D_H(\ell)$ with $\ell$ linear in the new pair. The
Poisson bracket of two functions in disjoint sets of variables vanishes, so
$[D_H(f),D_H(\ell)]=D_H(\{f,\ell\})=0$, so every element of $H(2m)$
commutes with both new degree $-1$ directions.  Restricted PBW realises $Z_{m+1}(U)$ on the tensor
product of the divided-power algebra of the new plane, of dimension $p^2$
and trivial for $H(2m)$, with $Z_m(\operatorname{Res} U)$.
\end{proof}

\begin{theorem}\label{thm:contact-standard}
Let $p>3$ and $m\ge1$. Put $\mathfrak k=K(2m+1;\mathbf1)^{(1)}$
and $\mathfrak k^+=K(2m+3;\mathbf1)^{(1)}$, with the natural inclusion.
Let $U$ be a finite-dimensional restricted $\mathfrak k^+_0$-module,
inflated trivially across the positive part and let $U'=\Res_{\mathfrak k_0}U$.
Write $z=D_K(t)$ and let $k_s$ be the one-dimensional $\mathfrak k_0$-module
on which $z$ acts by $s\in\mathbf F_p$ and $\mathfrak{sp}_{2m}$ acts by zero.
Then $\Res_{\mathfrak k}^{\mathfrak k^+} Z_{m+1}(U)$ has a filtration
$0=F_{-1}\subseteq F_0\subseteq\cdots\subseteq F_{2p-2}$ with
\[
 F_d/F_{d-1}\cong Z_m(U'\otimes k_{-d})^{\oplus n_d},\qquad
 n_d=\#\{(a,b):0\le a,b<p,\ a+b=d\}.
\]
In particular,
\begin{equation}\label{eq:contact-correct-row}
 [\Res Z_{m+1}(U)]
 =\sum_{0\le a,b<p}[Z_m(U'\otimes k_{-(a+b)})]
 =p\sum_{s\in\mathbf F_p}[Z_m(U'\otimes k_s)].
\end{equation}
\end{theorem}
\begin{proof}
Let $\xi,\eta$ denote the new degree-$-1$ directions and $\tau=D_K(1)$ the
shared degree-$-2$ direction. The contact bracket gives
\[
 [\xi,\eta]=\tau,\quad [z,\xi]=-\xi,\quad [z,\eta]=-\eta,
 \quad [\mathfrak{sp}_{2m},\xi]=[\mathfrak{sp}_{2m},\eta]=0.
\]
The old negative part $\mathfrak k_-$ commutes with $\xi,\eta$. We order the negative PBW basis
with the old directions first, followed by $\xi,\eta$. Define
\[
 F_d=\sum_{\substack{0\le a,b<p\\a+b\le d}}
 u_0(\mathfrak k_-)\xi^a\eta^b\otimes U.
\]
The relation $\eta\xi=\xi\eta-\tau$ lowers the number of new letters by two, so
reordering never raises this filtration. All negative restricted powers
are zero and the displayed monomials form a PBW basis.

Let $X\in\mathfrak k_i$ with $i>0$. We move $X$ through a word of $d$ new
letters. A term with $r\ge1$ commutations contains a nested Lie bracket
of degree $i-r$ and $d-r$ remaining new letters. If $i-r\ge0$, the
bracket acts on $U$ and its contribution has at most $d-r<d$ new letters.
If $i-r=-1$, the bracket has at most one new negative letter, so the
bound is $d-r+1=d-i<d$. If $i-r=-2$, the bracket is a multiple of the
old $\tau$ and the bound is $d-r<d$. Brackets of smaller degree vanish.
The term with $r=0$ kills $U$. So every old positive element sends
$\xi^a\eta^b\otimes U$ into $F_{a+b-1}$.

The old degree-zero action preserves the filtration and on the symbols
$\xi^a\eta^b\otimes U$ of degree $d$ it is $U'\otimes k_{-d}$,
with one copy for each pair $(a,b)$ of sum $d$. Commuting old
nonnegative elements past old negative PBW words stays inside the old
Lie algebra, so these facts also prove that every $F_d$ is a
$\mathfrak k$-submodule. Induction from the old nonnegative part now
gives a surjection from $n_d$ copies of $Z_m(U'\otimes k_{-d})$ onto
$F_d/F_{d-1}$. Their PBW bases agree, so it is an isomorphism.
The new-plane and cross-plane symplectic operators arising in
commutations act on $U$
and land in lower filtration terms. Each residue of $a+b$ occurs $p$ times among
the $p^2$ pairs, proving \eqref{eq:contact-correct-row}.
\end{proof}

\section{The symplectic plane}

\begin{proposition}\label{prop:sp-split}
Let $p>3$ and let the symplectic space split as an orthogonal sum of the
old $2m$-plane and a new plane. As modules for $\mathfrak{sp}(2m)$, with
$V_{2m}$ the natural module,
\begin{align*}
 V_{2m+2}&\cong V_{2m}\oplus k^{\oplus 2},\\
 \mathfrak{sp}(2m+2)
 &\cong
 \mathfrak{sp}(2m)\oplus V_{2m}^{\oplus 2}\oplus k^{\oplus 3}.
\end{align*}
For $d\ge0$,
\[
 V_{2m+2}^{\otimes d}
 \cong
 \bigoplus_{j=0}^{d}
 \bigl(V_{2m}^{\otimes j}\bigr)^{\oplus\binom{d}{j}2^{d-j}}.
\]
\end{proposition}

\begin{proof}
The new plane is the fixed space of $\mathfrak{sp}(2m)$.  A symplectic
endomorphism, written in blocks, has an old block in $\mathfrak{sp}(2m)$,
a new block in $\mathfrak{sp}(2)$ of dimension $3$ and a cross term of
dimension
\[
 (m+1)(2m+3)-m(2m+1)-3=4m,
\]
isomorphic to $V_{2m}^{\oplus 2}$.  Conjugation by $\operatorname{diag}(g,I)$
preserves the blocks.  Expanding the tensor power by choosing, in each factor,
the old plane or the two-dimensional trivial plane gives the last
decomposition.
\end{proof}

In the Contact tower the Euler element $z=D_K(t)$ acts by $-1$ on both
negative planes, hence by $-d$ on $V_{2m+2}^{\otimes d}$ and on every
summand of the decomposition above. This
is the shift recorded in \eqref{eq:contact-correct-row}.

\begin{proposition}\label{prop:sp-char}
Let $p>3$.  Let $\Delta_n(\lambda)$ be the Weyl module of
$G_n=\mathrm{Sp}_{2n}$ of dominant weight $\lambda$ and let $L_n(\lambda)$
be its simple head.  Let $M_0$ be the matrix of characteristic-zero
branching multiplicities for $G_n\downarrow G_{n-1}$.  For the one-step
embedding, $M_0(\lambda,\mu)\neq0$ only if $\lambda_i\ge\mu_i\ge\lambda_{i+2}$
for every $i$, where $\lambda_j=0$ once $j$ exceeds the rank.  Let $D_n$ be
the decomposition matrix in the dominance order. It is unitriangular with
finite rows, since only finitely many dominant weights lie below a given
one, so $D_n^{-1}$ exists and also has finite rows.  Then
\[
 \operatorname{ch}\Res\Delta_n(\lambda)
 =\sum_\mu M_0(\lambda,\mu)\,\operatorname{ch}\Delta_{n-1}(\mu),
\]
and
\[
 \bigl[\Res L_n(\lambda):L_{n-1}(\nu)\bigr]
 =(D_n^{-1} M_0 D_{n-1})(\lambda,\nu).
\]
For the fundamental module $\omega_i^n=L_n(\omega_i)$, the composition factors
and the socle series of $\omega_i^n\downarrow G_{n-1}$ are those of Baranov--Suprunenko
\cite[Theorem~1.1]{BaranovSuprunenko}.
\end{proposition}

\begin{proof}
The Weyl character formula is an identity in the group ring of the weight
lattice.  Restricting a character to the subgroup sums the same weight
spaces in every characteristic, so the restriction of
$\operatorname{ch}\Delta_n(\lambda)$ equals the characteristic-zero
restriction.  In characteristic zero, $\Delta=L$ and that restriction is
$M_0$.  Weyl characters form a basis because $D_n$ is unitriangular.
Simple characters are linearly independent, so composition multiplicities
are read from the character.  Substituting
$\operatorname{ch} L_n(\lambda)=\sum (D_n^{-1})(\lambda,\kappa)
\operatorname{ch}\Delta_n(\kappa)$ and expanding each restricted Weyl
character by $D_{n-1}$ gives the second formula.
\end{proof}

Proposition~\ref{prop:sp-char} is a statement about the algebraic group
$G_{n-1}$ and the weights $\nu$ occurring in it need not be
$p$-restricted.  The degree-zero input of
Theorems~\ref{thm:ham-standard} and \ref{thm:contact-standard} is a
restricted module, so the multiplicity required there is the
Jordan--H\"older multiplicity over $u_0(\mathfrak{sp}_{2n-2})$ and the
passage between the two is the Steinberg tensor product theorem.

\begin{proposition}\label{prop:steinberg-bridge}
Write $N=D_n^{-1}M_0D_{n-1}$ and, for a dominant weight $\nu$ of
$G_{n-1}$, let $\nu=\nu_0+p\nu_1$ with $\nu_0$ $p$-restricted.  For
$p$-restricted $\lambda$ and $p$-restricted $\mu$,
\[
 \bigl[\Res_{\mathfrak{sp}_{2n-2}}L_n(\lambda):L_{n-1}(\mu)\bigr]
 =\sum_{\nu:\ \nu_0=\mu}N(\lambda,\nu)\,\dim L_{n-1}(\nu_1),
\]
the sum being finite.
\end{proposition}

\begin{proof}
A composition series of $\Res_{G_{n-1}}L_n(\lambda)$ is in particular a
filtration by restricted $\mathfrak{sp}_{2n-2}$-modules and
Proposition~\ref{prop:sp-char} counts its factors $L_{n-1}(\nu)$ with
multiplicity $N(\lambda,\nu)$.  By the Steinberg tensor product theorem
\cite[II.3.17]{Jantzen},
$L_{n-1}(\nu)\cong L_{n-1}(\nu_0)\otimes L_{n-1}(\nu_1)^{[1]}$ and the
Frobenius twist is trivial as a module for the Lie algebra.  Hence
$L_{n-1}(\nu)$ restricts to
$L_{n-1}(\nu_0)^{\oplus\dim L_{n-1}(\nu_1)}$ over
$u_0(\mathfrak{sp}_{2n-2})$.  It remains to collect the terms with $\nu_0=\mu$.  The sum is finite because
$\Res_{G_{n-1}}L_n(\lambda)$ is finite dimensional and has
finitely many composition factors.
\end{proof}

As an example of a Frobenius contribution, let $p=5$ and consider the
$\mathrm{Sp}_4$ Steinberg module $L(8,4)$, in partition coordinates.
Its simple-coroot pairings are $4,4$, so its highest weight is
$p$-restricted. We restrict to the symplectic group on the first plane.
Every weight has first coordinate at most $8$: each positive type-$C_2$
root has nonnegative first coordinate and weights are obtained from
$(8,4)$ by subtracting positive roots. The highest vector has first
coordinate $8$. Since $8$ is the largest first coordinate and it occurs,
the restriction of $L(8,4)$ to $\mathrm{Sp}_2$ has $L_{\mathrm{Sp}_2}(8)$ as a
composition factor.
This label is not $5$-restricted. Since $8=3+5$, its Lie-algebra
restriction is $L(3)^{\oplus2}$ by
Proposition~\ref{prop:steinberg-bridge}.

For Hamiltonian induction, Theorem~\ref{thm:ham-standard} multiplies the
restricted symplectic branching by $p^2$. For Contact, let
$b_{U;\mu,\zeta}$ be the multiplicity in $U'$ of the simple restricted
$\mathfrak k_0$-module $L_m(\mu)\otimes k_\zeta$, on which $z$ acts by
$\zeta$ and $\mathfrak{sp}_{2m}$ acts through the simple restricted module
$L_m(\mu)$.
Exactness of parabolic induction and \eqref{eq:contact-correct-row} give
\[
 [\Res Z_{m+1}(U)]
 =p\sum_{\mu,\zeta,s}b_{U;\mu,\zeta}
       [Z_m(L_m(\mu)\otimes k_{\zeta+s})].
\]
The symplectic multiplicities are those of
Proposition~\ref{prop:steinberg-bridge}.

\subsection{A rank-two Contact example}
\label{subsec:contact-example}
For $\Cont(3;\mathbf1)^{(1)}\subset\Cont(5;\mathbf1)^{(1)}$, let $U_\zeta$ be the one-dimensional source
with trivial $\mathfrak{sp}_4$-action and Euler weight
$\zeta\in\mathbf F_p$. Formula~\eqref{eq:contact-correct-row} becomes
\[
 [\Res Z_2(U_\zeta)]=p\sum_{s\in\mathbf F_p}[Z_1(k_s)].
\]
To find its simple factors we realise the baby Verma modules on functions.
On $O=k[x,y,t]/(x^p,y^p,t^p)$ put
\[
 \rho_\lambda(f)g=D_K(f)g+\lambda f_tg,
 \qquad R_\lambda=(O,\rho_\lambda).
\]
The top monomial is killed by the positive part and has Euler weight
$\lambda-4$. Applying negative PBW monomials gives a triangular basis:
the leading terms are the ordinary partial derivatives of the top
monomial, with nonzero factorial coefficients, while the other terms have lower
$t$-degree. The contact bracket and the restricted-power identity used in
Proposition~\ref{prop:towers} give a restricted action for
$\lambda\in\mathbf F_p$. Thus $R_\lambda\cong Z_1(k_{\lambda-4})$.
The same argument on $k[x,y,u,v,t]/(x^p,y^p,u^p,v^p,t^p)$, with $(u,v)$ the new symplectic pair, gives
$Z_2(U_\zeta)\cong R^{(5)}_{\zeta+6}$.
Under the old Contact algebra, the subspace $u^iv^jO$ is stable and its
action is $R_{\zeta+6+i+j}$. Each residue occurs $p$ times, recovering
the formula from the action.

Constants form a trivial submodule of $R_0$. By Holmes' exceptional
weight and dimension formulas the source weight $-4$ is exceptional and
$\mathcal B=R_0/k$ is its simple head, of dimension $p^3-1$
\cite[Section~1 and Theorem~5.4]{HolmesContact}. The residue pairing identifies $R_4$ with $R_0^*$:
$\operatorname{div}D_K(f)=4f_t$, so integration by parts gives the
contragredient action. Hence $\mathcal A=\ker(\operatorname{Res}:R_4\to k)$
is simple of dimension $p^3-1$. The other $R_\lambda$, with
$\lambda\notin\{0,4\}$, are simple by the nonexceptional classification
in the same reference. Their common negative kernel is the constant
line, with Euler weight $\lambda$, so these simples are pairwise
nonisomorphic. The modules $\mathcal A,\mathcal B$ are distinct: their common
kernels for the negative part have dimensions $1$ and $2$, respectively.
For $\mathcal B$ this kernel is spanned by the classes of $x$ and $y$, as
one sees by solving the equations given by the three negative operators
$\partial_t$, $\partial_y+x\partial_t$ and $-\partial_x+y\partial_t$.
Consequently, for every $\zeta\in\mathbf F_p$,
\[
 [\Res Z_2(U_\zeta)]
 =2p[k]+p[\mathcal A]+p[\mathcal B]
   +p\sum_{\lambda\in\mathbf F_p\setminus\{0,4\}}[R_\lambda].
\]
At $p=5$ the multiplicities are $10$ for $k$ and $5$ for each of
$\mathcal A,\mathcal B,R_1,R_2,R_3$, with dimensions $1,124,124,125,125,125$,
so the total is $10+5\cdot623=3125$. At $p=7$ the multiplicities are $14$ for $k$ and
$7$ for $\mathcal A,\mathcal B,R_1,R_2,R_3,R_5,R_6$, giving
$14+14\cdot342+35\cdot343=16807$.

\end{document}